\documentclass[11pt]{article}
\usepackage[margin=1in]{geometry}
\usepackage{amsmath,amssymb,amsthm,mathtools}
\usepackage{indentfirst}
\usepackage[unicode,bookmarksnumbered=true,bookmarksopen=true]{hyperref}
\usepackage[capitalise,nameinlink,noabbrev]{cleveref}
\hypersetup{colorlinks=true,linkcolor=blue,citecolor=blue,urlcolor=blue,pdftitle={Paper draft}}
\newtheorem{theorem}{Theorem}[section]
\newtheorem{proposition}[theorem]{Proposition}

\theoremstyle{definition}
\newtheorem{definition}[theorem]{Definition}
\newtheorem{example}[theorem]{Example}
\theoremstyle{remark}
\newtheorem{remark}[theorem]{Remark}
\newcommand{\iso}{\equiv}

\newcommand{\K}{\mathbb K}

\theoremstyle{plain}
\newtheorem{Remark}[theorem]{Remark}
\title{The Isometric Classification of $c_{0,\mathcal F}$ }
\author{Mengxin Sun and Roni Chan}
\date{October 2026}
\begin{document}
\maketitle

\begin{abstract}
In this paper, we investigate the isometric classification of Banach spaces 
of bounded scalar-valued functions converging to zero 
along fronts on the natural numbers. For a nontrivial 
front $\mathcal F$ on $\omega$, we consider the Banach 
space $c_{0,\mathcal F}$ of bounded scalar-valued functions 
converging to zero along $\mathcal F$, equipped with the 
supremum norm. Using a decomposition of fronts into fibers 
determined by the minimum elements of their members, we 
establish that $c_{0,\mathcal F}$ is isometrically isomorphic 
to one of three spaces: $c_0$, $c_0\oplus_\infty\ell_\infty$, 
or $c_0(\ell_\infty)$. For barriers, the classification 
reduces to two cases: $c_0$ for $\mathcal B=[\omega]^1$ 
and $c_0(\ell_\infty)$ otherwise. In particular, for every 
integer $r\geq 2$, the space $c_{0,[\omega]^r}$ is 
isometrically isomorphic to $c_0(\ell_\infty)$.
\end{abstract}

\section{Introduction}\label{sec:intro}
Ordinary sequence convergence can be generalized using 
fronts and barriers. Recall that fronts and barriers are 
families of finite subsets on infinite subsets of $\omega$ 
that form antichains with respect to the initial segment 
relation and inclusion, respectively. Consequently, every 
barrier is a front. For an integer $r\geq 1$ and any infinite subset $M$ of $\omega$, we use $[M]^r$ to denote the collection of all $r$-element subsets of $M$, which is a barrier on $M$ as discussed in \hyperref[ex:fixed-barrier]{Example~\ref*{ex:fixed-barrier}}. We use $[M]^{<\omega}$ to denote the family of all finite subsets of $M$ and $[M]^{\infty}$ to denote all the infinite subsets of $M$. Kubi\'s and Szeptycki~\cite{KubisSzeptycki} define convergence of a function $f:[\omega]^r\to\mathbb K\in\{\mathbb R,\mathbb C\}$ to a limit $L\in\mathbb K$ along $[\omega]^r$ for any $r\geq 1$ as follows:
\[
    \forall\varepsilon>0,\quad
    \exists F\in[\omega]^{<\omega},\quad
    s\in[\omega\setminus F]^r
    \implies |f(s)-L|<\varepsilon.
\]

Following Corral et al.~\cite{corral2023}, for a front $\mathcal F$ on an infinite subset of $\omega$, a function $f:\mathcal F\to\mathbb K$ converges to zero along $\mathcal F$ if
\[
    \forall\varepsilon>0,\quad
    \exists F\in[\omega]^{<\omega}\quad
    \Longrightarrow\quad
    f[\mathcal F\upharpoonright(\omega\setminus F)]
    \subseteq\{a\in\mathbb K:|a|<\varepsilon\}.
\]
where the restriction notation $\upharpoonright$ is recalled in \hyperref[definition:2-1]{Definition~\ref*{definition:2-1}}. As a special case of fronts, barriers inherit the same definition of convergence.

In functional analysis, two important sequence spaces are the bounded sequence space $\ell_\infty$ and its subspace, the null sequence space $c_0$. The definition of $c_0$ then extends to $c_{0,\mathcal F}$ and $c_{0,\mathcal B}$, the spaces of all bounded functions $f:\mathcal F\to\mathbb K$ and $f:\mathcal B\to\mathbb K$ converging to zero along $\mathcal F$ and $\mathcal B$, respectively. Inspired by M\'oricz's result~\cite{Moricz1991} on bounded Pringsheim-null double sequences, we study the isometric structure of $c_{0,\mathcal F}$ and $c_{0,\mathcal B}$. For a front $\mathcal F$, we call the subfamily 
$\Gamma_n=\{s\in\mathcal F:\min s=n\}$ its $n$-th fiber. Using fiber decompositions, we identify three possible isometric types for $c_{0,\mathcal F}$:
\begin{equation}\label{eq:front-main}
    c_0,\qquad c_0\oplus_\infty\ell_\infty,\qquad c_0(\ell_\infty).
\end{equation}
These spaces are further discussed in \hyperref[sec:spaces]{Section~\ref*{sec:spaces}}.

For barriers $\mathcal B$, the classification reduces to
\begin{equation}\label{eq:barrier-main}
    c_{0,\mathcal B}\equiv
    \begin{cases}
        c_0, & \mathcal B=[\omega]^1,\\
        c_0(\ell_\infty), & \text{otherwise}.
    \end{cases}
\end{equation}
In particular, \hyperref[sec:fixed]{Section~\ref*{sec:fixed}} shows that, for every integer $r\geq 2$, the space $c_{0,[\omega]^r}$ of all bounded functions $f:[\omega]^r\to\mathbb K$ converging to zero along $[\omega]^r$ is isometrically isomorphic to $c_0(\ell_\infty)$. By the structure of $[\omega]^r$, we can construct explicit isometric isomorphisms without using fiber decomposition.

\hyperref[sec:fronts]{Section~\ref*{sec:fronts}} develops the required background on fronts and barriers, with some useful examples. Furthermore, as shown in \hyperref[prop:sectionprop]{Proposition~\ref*{prop:sectionprop}}, all fronts can be decomposed into fronts of lower complexity. This is the motivation of fiber decomposition in \hyperref[sec:fibers]{Section~\ref*{sec:fibers}}. \hyperref[sec:spaces]{Section~\ref*{sec:spaces}} recalls basic results on Banach spaces and further recalls the isometric structure of
\[
    c_0(\ell_\infty)=\{(\bar x_n)_{n\in\omega}:
    \bar x_n\in\ell_\infty,\ \lim_{n\to\infty}\|\bar x_n\|_\infty=0\}.
\]
Furthermore, \hyperref[thm:threecases]{Theorem~\ref*{thm:threecases}} states the three-case isometric classification of $c_0((\ell_\infty(\Gamma_n))_{n\in\omega})$, which provides the foundation for our main results. The isometric classification in \hyperref[sec:fixed]{Section~\ref*{sec:fixed}} serves as an introduction to the classification of $c_{0,\mathcal F}$ and $c_{0,\mathcal B}$. Finally, \hyperref[sec:fibers]{Section~\ref*{sec:fibers}} establishes the main results \eqref{eq:front-main} and \eqref{eq:barrier-main} using fibers.

\section{Fronts and Barriers}\label{sec:fronts}
Fronts and barriers arise naturally from Ramsey theory and possess rich combinatorial structures. In particular, unlike the fixed-dimensional families $[\omega]^r$, 
fronts and barriers may contain elements of varying cardinalities. These properties motivate the study of convergence along arbitrary barriers and their associated sequence spaces.

In this section, we recall some basic combinatorial properties of fronts and barriers. 

\begin{definition}\label{definition:2-1}
    
For a family $\mathcal F\subseteq[\omega]^{<\omega}$ and an arbitrary set $M\subseteq\omega$, define its \emph{restriction to $M$} by
\[
 \mathcal F\upharpoonright M=\{s\in\mathcal F:s\subseteq M\}.
\]
\end{definition}

We now introduce the definitions of fronts and barriers, following Corral, Memarpanahi, and Szeptycki~\cite{CorralMemarpanahiSzeptycki}.
\begin{definition}\label{def:front}
Let $M\in[\omega]^\infty$. A family $\mathcal F\subseteq[M]^{<\omega}$ is a \emph{front on $M$} if it is an antichain with respect to $\sqsubseteq$ and for every $N\in[M]^\infty$ there is $s\in\mathcal F$ with $s\sqsubseteq N$. 
\end{definition}
\begin{definition}\label{def:barrier}
Let $M\in[\omega]^\infty$. A family $\mathcal B\subseteq[M]^{<\omega}$ is a \emph{barrier on $M$} if it is an antichain with respect to $\subseteq$ and for every $N\in[M]^\infty$ there is $s\in\mathcal B$ with $s\sqsubseteq N$.
\end{definition}

\begin{Remark} 
Following Nash-Williams~\cite{nashwilliams1965}, we call the second condition in \hyperref[def:front]{Definition~\ref*{def:front}} 
and \hyperref[def:barrier]{Definition~\ref*{def:barrier}} 
the P-block property. \emph{P-block property}. 
Unless otherwise specified, all fronts and barriers are on 
$\omega$. Every front and barrier is at most countable, 
since it is a subfamily of the countable family 
$[\omega]^{<\omega}$. Note that $\{\varnothing\}$ is a barrier and hence 
also a front, which we call the \emph{trivial barrier} or 
\emph{trivial front}. Throughout this paper, unless otherwise 
specified, we consider only nontrivial fronts and barriers.
\end{Remark} 

It is obvious that every barrier on $M$ is a front on $M$.
Moreover, we recall the following standard results from
Todorcevic~\cite{Todorcevic}, based on the well-known
Nash-Williams theorem~\cite{nashwilliams1965}. For every front
$\mathcal F$ on $M$ and every $N\in[M]^\infty$,
there exists a unique $s\in\mathcal F$ such that
$s\sqsubseteq N$. For every front $\mathcal F$ on $M$,
there is an infinite $P\subseteq M$ such
that $\mathcal F\upharpoonright P$ is a barrier on $P$.
Furthermore, if
$\mathcal F=\mathcal F_0\cup\cdots\cup\mathcal F_k$
is a finite partition of a front on $M$, then there
exist $N\in[M]^\infty$ and $i\le k$ such that
$\mathcal F_i\upharpoonright N
=\mathcal F\upharpoonright N$,
and this restriction is a barrier on $N$.
Finally, restrictions of fronts and barriers to
infinite subsets of their underlying sets remain
fronts and barriers, respectively.

We now give some examples of fronts and barriers.
\begin{example}\label{ex:fixed-barrier} For each $r\ge1$ and infinite $M\subseteq\omega$, $[M]^r$ is a barrier on $M$.\end{example}
\begin{example}\label{ex:schreier}
The Schreier family, following Schreier~\cite{Schreier1930}, is defined by $\mathcal S=\{s\in[\omega]^{<\omega}\setminus\{\varnothing\}:|s|=\min(s)+1\}$ and is a barrier on $\omega$.
\end{example}
\begin{proof}
If $s\subsetneq t$ are in $\mathcal S$, then $|s|<|t|$ while $|t|=\min(t)+1\le\min(s)+1=|s|$, a contradiction. For $N=\{n_0<n_1<\cdots\}$, the first $n_0+1$ elements of $N$ form a member of $\mathcal S$ and an initial segment of $N$.
\end{proof}
\begin{example}\label{ex:front-not-barrier}
$\mathcal F=\{\{0,n\}:n>0\}\cup\{\{n\}:n>0\}$ is a front on $\omega$ but not a barrier.
\end{example}
\begin{definition}\label{def:section}
For $n\in M$ write $M/n=\{m\in M:m>n\}$. If $\varnothing\notin\mathcal F$ and $\mathcal F$ is a front on $M$, define its $n$-th section by
\[\mathcal F_n=\{s\in[M/n]^{<\omega}:\{n\}\cup s\in\mathcal F\}.\]
\end{definition}
\begin{proposition}\label{prop:sectionprop}
Let $\mathcal F$ be a front on $M$. 
For every $n\in M$, the section $\mathcal F_n$ is a 
nonempty front on $M/n$. Moreover, 
if $\mathcal F$ is a barrier on $M$, then $\mathcal F_n$ 
is a barrier on $M/n$. The families 
$\{\{n\}\cup s:s\in\mathcal F_n\}$, indexed by $n\in M$, 
are pairwise disjoint, and
\[
    \mathcal F=
    \bigsqcup_{n\in M}
    \{\{n\}\cup s:s\in\mathcal F_n\}.
\]
\end{proposition}

\begin{proof}
The antichain property of $\mathcal F_n$ with respect 
to $\sqsubseteq$ follows from that of $\mathcal F$. 
For every $N\in[M/n]^\infty$, the P-block property 
of $\mathcal F$ yields some $t\in\mathcal F$ such that 
$t\sqsubseteq\{n\}\cup N$. Hence 
$t\setminus\{n\}\in\mathcal F_n$ and 
$t\setminus\{n\}\sqsubseteq N$. Thus $\mathcal F_n$ 
is a nonempty front on $M/n$.
If $\mathcal F$ is a barrier, then $\mathcal F_n$ 
is also an antichain with respect to inclusion. Finally, every member 
of $\mathcal F$ has a unique minimum, yielding the 
pairwise disjointness and the stated decomposition.
\end{proof}

Fibers, presented in 
\hyperref[sec:fibers]{Section~\ref*{sec:fibers}}, 
arise naturally from the sections defined in 
\hyperref[def:section]{Definition~\ref*{def:section}}. 
The decomposition presented in the preceding proposition 
then motivates the fiber decomposition in 
\hyperref[sec:fibers]{Section~\ref*{sec:fibers}}.

\section{General Sequence Spaces and Their Isometric Isomorphisms}\label{sec:spaces}
In this section, we recall some Banach spaces and their isometric structures needed for \hyperref[sec:fixed]{Sections~\ref*{sec:fixed}} and~\hyperref[sec:fibers]{\ref*{sec:fibers}}. 

In this and subsequent sections, we take $\K\in\{\mathbb R,\mathbb C\}$ and write $X\iso Y$ to mean that the normed spaces $X$ and $Y$ are isometrically isomorphic, that is, there exists a surjective linear isometry from $X$ to $Y$. 
\subsection{Bounded Sequence Spaces and Null Sequence Spaces}\label{subsec:bounded}
Two classical Banach sequence spaces are the 
space of bounded sequences $\ell_\infty$ and the space 
of null sequences $c_0$. In this subsection, we recall 
their generalizations.
\begin{definition}\label{def:bounded}
For a normed space $X$ and a set $\Gamma$, let
\[\ell_\infty(\Gamma;X)=\{f:\Gamma\to X:\sup_{\gamma\in\Gamma}\|f(\gamma)\|_X<\infty\}.\]
Each $f\in \ell_\infty(\Gamma;X)$ can also be naturally seen as $(x_\gamma)_{\gamma\in\Gamma}\in X^\Gamma$. We will use both notation throughout the paper.\\
Write $\ell_\infty(X)=\ell_\infty(\omega;X)$, 
$\ell_\infty(\Gamma)=\ell_\infty(\Gamma;\K)$ and $\ell_\infty(\varnothing;X)=\{0\}$. Note that the notation $\ell_\infty(X)$ with $X$ as the target space and $\ell_\infty(\Gamma)$ with $\Gamma$ as the index set should cause no confusion. For normed spaces $(X_i)_{i\in I}$, write
\[
    \ell_\infty((X_i)_{i\in I})
    =
    \left\{
        (x_i)_{i\in I}\in\prod_{i\in I}X_i,\ 
        \sup_{i\in I}\|x_i\|_{X_i}<\infty
    \right\}.
\]
All spaces carry the supremum norm.
\end{definition}

\begin{definition}\label{def:ell-d}
For $d\in\omega$, let $\ell_\infty^d=(\K^d,\|\cdot\|_\infty)$ and $\ell_\infty^0=\{0\}$.
\end{definition}

For a Cauchy sequence of one of the spaces $\ell_\infty(\Gamma;X)$ or $\ell_\infty((X_i)_{i\in I})$, each coordinate is Cauchy in its Banach space and has a limit. The uniform Cauchy bound makes the resulting family bounded and yields convergence in the supremum norm. Hence we have the following:
\begin{proposition}\label{prop:bounded-banach}
If $X$ and all $X_n$ are Banach spaces, then $\ell_\infty(\Gamma;X)$ and $\ell_\infty((X_n)_{n\in\omega})$ are Banach spaces.
\end{proposition}
Using the reindexing technique described below, we get the following result:
\begin{proposition}\label{prop:bounded-reindex}
If $h:\Lambda\to\Gamma$ is a bijection, then the map
$f\mapsto f\circ h$ is a surjective linear isometry
$\ell_\infty(\Gamma;X)\to\ell_\infty(\Lambda;X)$.
In particular, $\ell_\infty(\Gamma)\iso\ell_\infty^d$
for every finite set $\Gamma$ with $|\Gamma|=d$, and
$\ell_\infty(\Gamma)\iso\ell_\infty$ for every 
countably infinite set $\Gamma$.
\end{proposition}

\begin{definition}\label{def:c0}
For a normed linear space $X$ and an index set $\Gamma$, 
we define
\[
c_0(\Gamma;X)
=
\left\{
f\in\ell_\infty(\Gamma;X):
\{\gamma\in\Gamma:\|f(\gamma)\|_X\geq\varepsilon\}
\text{ is finite for each }\varepsilon>0
\right\}.
\]
If $\Gamma = \omega$, then the above condition is equivalent to $\|x_n\|_X\to 0$ as $n\to\infty$.
Write $c_0(X)=c_0(\omega;X)$, 
$c_0(\Gamma)=c_0(\Gamma;\K)$, and 
$c_0(\varnothing;X)=\{0\}$. Again, note that the notation $c_0(X)$ with $X$ as the target space and $c_0(\Gamma)$ with $\Gamma$ as the index set should cause no confusion. For a family of normed spaces $(X_i)_{i\in I}$, write
\[
    c_0((X_i)_{i\in I})
    =
    \left\{
        (x_i)_{i\in I}\in\prod_{i\in I}X_i,\ 
        \{i\in I:\|x_i\|_{X_i}\geq\varepsilon\}
        \text{ is finite for each }\varepsilon>0
    \right\}.
\]
If $I=\omega$, then the above condition is equivalent 
to $\|x_n\|_{X_n}\to 0$ as $n\to\infty$.
\end{definition}
\begin{Remark}  \label{Remark:Banach2}
The spaces $c_0(\Gamma;X)$ and $c_0((X_i)_{i\in I})$ 
are closed linear subspaces of $\ell_\infty(\Gamma;X)$ 
and $\ell_\infty((X_i)_{i\in I})$, respectively. 
Consequently, they are Banach spaces whenever 
$X$ and all $X_i$ are Banach spaces.
\end{Remark}
\begin{definition}\label{def:sum}
For normed spaces $X,Y$, write 
$X\oplus_\infty Y=X\times Y$ with 
$\|(x,y)\|=\max\{\|x\|_X,\|y\|_Y\}$. More generally, for a finite family of normed spaces 
$(X_i)_{i=1}^n$, define
\[
    \bigoplus_{i=1}^n{}_\infty X_i
    =\prod_{i=1}^n X_i,
    \qquad
    \|(x_i)_{i=1}^n\|
    =\max_{1\leq i\leq n}\|x_i\|_{X_i}.
\]
One can find that $X\oplus_\infty Y$ is $\ell_\infty((X,Y))$ and $\bigoplus_{i=1}^n{}_\infty X_i$ is $\ell_\infty((X_i)_{i=1}^{n})$.
\end{definition}
\subsection{Some Important Banach Spaces and Their Isometric Structures}\label{subsec:reindex}

In this subsection, we recall several results concerning isometric isomorphisms between sequence spaces, some using the reindexing technique. In particular, the following proposition is an analogue of \hyperref[prop:bounded-reindex]{Proposition~\ref*{prop:bounded-reindex}} for null sequence spaces.
\begin{proposition}
\label{prop:null-reindex}
For a bijection $h:\Lambda\to\Gamma$, the map 
$f\mapsto f\circ h$ is a surjective linear isometry
$c_0(\Gamma;X)\to c_0(\Lambda;X)$.
\end{proposition}

\begin{Remark}\label{prop:coordinate-iso}
If $X_n\iso Y_n$ for all $n$, then $c_0((X_n)_{n\in\omega})\iso c_0((Y_n)_{n\in\omega})$. In particular, $X\iso Y$ implies $c_0(X)\iso c_0(Y)$.
\end{Remark}

By \hyperref[def:sum]{Definition~\ref*{def:sum}}, 
we can obtain the following results:
\begin{proposition}\label{prop:split}
If $I=A\bigsqcup B$ and $(X_i)_{i\in I}$ are normed spaces, then
\[
    c_0((X_i)_{i\in I})
    \iso
    c_0((X_i)_{i\in A})\oplus_\infty c_0((X_i)_{i\in B}).
\]
More generally, if $I=\bigsqcup_{j=1}^n A_j$, then
\[
    c_0((X_i)_{i\in I})
    \iso
    \bigoplus_{j=1}^n{}_\infty c_0((X_i)_{i\in A_j}).
\]
\end{proposition}

\begin{proposition}\label{prop:finite-sum}
Let $I=\{i_1,\ldots,i_k\}$ be a finite index set and 
let $(X_i)_{i\in I}$ be a family of normed spaces. Then the identity map from $\bigoplus_{j=1}^{k}{}_\infty X_{i_j}$ to $ c_0((X_i)_{i\in I})$ gives:
\[
    c_0((X_i)_{i\in I})
    \iso
    \bigoplus_{j=1}^{k}{}_\infty X_{i_j}.
\]
Since we using identity map as isometric isomorphism, two spaces are in fact directly equal to each other.
\end{proposition}
\begin{proposition}
\label{prop:finite-concatenation}
Let $d_1,\ldots,d_k$ be positive integers and put
$d=\sum_{j=1}^{k}d_j$. Then
\[
    \bigoplus_{j=1}^{k}{}_\infty\ell_\infty^{d_j}
    \equiv\ell_\infty^d.
\]
\end{proposition}

We now recall several spaces and introduce notational
conventions for their elements that will be used in
\hyperref[thm:threecases]{Theorem~\ref*{thm:threecases}}.
These conventions are introduced only for convenience and to
distinguish sequences of sequences from ordinary
sequences.

Following \hyperref[def:c0]{Definition~\ref*{def:c0}},
elements of $c_0(\ell_\infty)$ are sequences of bounded
sequences. We use the notation $(\bar{x}_n)_{n\in\omega}$,
where, for each $n\in\omega$,
\[
    \bar{x}_n=(\bar{x}_n(m))_{m\in\omega}\in\ell_\infty.
\]

For a subset $S\subseteq\omega$, we denote
the elements of $c_0((\ell_\infty)_{n\in S})$ by
$(\bar{x}_n)_{n\in S}$, where, for each $n\in S$,
\[
    \bar{x}_n=(\bar{x}_n(m))_{m\in\omega}\in\ell_\infty.
\]
In particular, taking $S=\omega$ gives the space
$c_0(\ell_\infty)$.

Moreover for a sequence of positive integers
$(d_n)_{n\in\omega}$, we will keep the same notational convention for the elements of
$c_0((\ell_\infty^{d_n})_{n\in\omega})$. We also denote
them by $(\bar{x}_n)_{n\in\omega}$, where
\[
    \bar{x}_n=(\bar{x}_n(m))_{m=0}^{d_n-1}
    \in\ell_\infty^{d_n}.
\]

In particular, taking $d_n=d$ for every $n\in\omega$
gives the space $c_0(\ell_\infty^d)$. In all the above
cases, $\|\bar{x}_n\|_\infty\to 0$ as $n\to\infty$.

For intuition, we can view elements of $c_0(\ell_\infty)$
as infinite matrices and elements of
$c_0(\ell_\infty^d)$ as matrices with infinitely many rows
and $d$ columns. For a specific entry $\bar{x}_n(m)$,
$n$ refers to its row and $m$ refers to its column.

The following proposition contains several useful results
needed in the proof of
\hyperref[thm:threecases]{Theorem~\ref*{thm:threecases}}.
We will prove one of them and provide constructions of
the isometric isomorphisms for the others.
\begin{proposition}
\label{prop:absorption}
For every $d\in\omega$, the following isometric 
identifications hold:
\[
\begin{aligned}
    c_0(\ell_\infty)\oplus_\infty c_0
    &\equiv c_0(\ell_\infty),\\
    c_0(\ell_\infty)\oplus_\infty\ell_\infty^d
    &\equiv c_0(\ell_\infty),\\
    c_0(\ell_\infty)\oplus_\infty\ell_\infty
    &\equiv c_0(\ell_\infty),\\
    \ell_\infty\oplus_\infty\ell_\infty
    &\equiv\ell_\infty.
\end{aligned}
\]
\end{proposition}

\begin{proof}
We prove the first identification. Take
$(\bar x_n)_{n\in\omega}\in c_0(\ell_\infty)$ and
$y=(y_n)_{n\in\omega}\in c_0$. Define
\[
    \Phi:c_0(\ell_\infty)\oplus_\infty c_0
    \to c_0(\ell_\infty)
\]
by
\[
    \Phi((\bar x_n)_{n\in\omega},y)
    =(\bar z_n)_{n\in\omega},
\]
where
\[
    \bar z_n=(y_n,\bar x_n(0),\bar x_n(1),\ldots).
\]

To see that $\Phi$ is well-defined, note that
\[
    \|\bar z_n\|_\infty
    =\max\{|y_n|,\|\bar x_n\|_\infty\}.
\]
Since $y\in c_0$ and
$(\bar x_n)_{n\in\omega}\in c_0(\ell_\infty)$,
we have
\[
    \lim_{n\to\infty}\|\bar z_n\|_\infty
    =\lim_{n\to\infty}
    \max\{|y_n|,\|\bar x_n\|_\infty\}=0.
\]
Thus $\Phi$ is well-defined. Linearity follows from 
the coordinatewise construction. To see that $\Phi$ 
is an isometry, observe that
\[
\begin{aligned}
    \|\Phi((\bar x_n),y)\|
    &=\sup_{n\in\omega}\|\bar z_n\|_\infty\\
    &=\sup_{n\in\omega}
      \max\{|y_n|,\|\bar x_n\|_\infty\}\\
    &=\max\left\{
        \sup_{n\in\omega}|y_n|,
        \sup_{n\in\omega}\|\bar x_n\|_\infty
      \right\}\\
    &=\|((\bar x_n),y)\|.
\end{aligned}
\]

To show surjectivity, take
$(\bar z_n)_{n\in\omega}\in c_0(\ell_\infty)$
and define
\[
    y_n=\bar z_n(0),
    \qquad
    \bar x_n(m)=\bar z_n(m+1).
\]
Since
\[
    |y_n|\leq\|\bar z_n\|_\infty\to 0,
    \qquad
    \|\bar x_n\|_\infty
    \leq\|\bar z_n\|_\infty\to 0,
\]
we have $y\in c_0$ and
$(\bar x_n)_{n\in\omega}\in c_0(\ell_\infty)$.
Moreover,
\[
    \Phi((\bar x_n),y)=(\bar z_n).
\]
Hence $\Phi$ is a surjective linear isometry.

For the second identification, consider the map
\[
    \Phi_2:c_0(\ell_\infty)\oplus_\infty\ell_\infty^d
    \to c_0(\ell_\infty)
\]
defined by
\[
\begin{aligned}
    &\Phi_2((\bar x_n),(a_0,\ldots,a_{d-1}))\\
    &\quad=\bigl(
        (a_0,\ldots,a_{d-1},
        \bar x_0(0),\bar x_0(1),\ldots),
        \bar x_1,\bar x_2,\ldots
    \bigr).
\end{aligned}
\]

For the third identification, consider the map
\[
    \Phi_3:c_0(\ell_\infty)\oplus_\infty\ell_\infty
    \to c_0(\ell_\infty)
\]
defined by
\[
    \Phi_3((\bar x_n)_{n\in\omega},y)
    =(y,\bar x_0,\bar x_1,\ldots).
\]

Finally, for the fourth identification, consider the map
\[
    \Phi_4:\ell_\infty\oplus_\infty\ell_\infty
    \to\ell_\infty
\]
defined by
\[
    \Phi_4((x_n)_{n\in\omega},(y_n)_{n\in\omega})
    =(x_0,y_0,x_1,y_1,\ldots).
\]
Using arguments similar to those for the first 
identification, one can verify that each of these maps 
is a surjective linear isometry.
\end{proof}

As a consequence, for every positive integer $k$,
\[
    \underbrace{
        \ell_\infty\oplus_\infty\cdots\oplus_\infty\ell_\infty
    }_{k\text{ times}}
    \iso\ell_\infty.
\].
\subsection{The Three-Case Isometric Classification of $c_0((\ell_\infty(\Gamma_n))_{n\in\omega})$}\label{subsec:threecases}
We now introduce one of the main results of this section, which will also be applied in \hyperref[sec:fibers]{Section~\ref*{sec:fibers}}.

Let $(\Gamma_n)_{n\in\omega}$ be nonempty, at most countable sets. We consider a special case of $ c_0((X_i)_{i\in I})$: 
\[
    c_0\bigl((\ell_\infty(\Gamma_n))_{n\in\omega}\bigr)
    =
    \left\{(x_n)_{n\in\omega}:
    x_n\in\ell_\infty(\Gamma_n),\
    \|x_n\|_{\ell_\infty(\Gamma_n)}\to 0
    \right\}
\]
with norm
\[
    \|(x_n)_{n\in\omega}\|
    =
    \sup_{n\in\omega}\|x_n\|_{\ell_\infty(\Gamma_n)}.
\]
\begin{theorem}[Isometric Classification of $c_0\bigl((\ell_\infty(\Gamma_n))_{n\in\omega}\bigr)$]\label{thm:threecases}
Put $S=\{n\in\omega:|\Gamma_n|=\aleph_0\}$. Then
\[
c_0((\ell_\infty(\Gamma_n))_{n\in\omega})\iso
\begin{cases}
c_0,& S=\varnothing,\\
c_0\oplus_\infty\ell_\infty,&0<|S|<\aleph_0,\\
c_0(\ell_\infty),&|S|=\aleph_0.
\end{cases}
\]
\end{theorem}
\begin{proof}
Let $F=\omega\setminus S$. Then $S\bigsqcup F=\omega$.
\hyperref[prop:split]{Proposition~\ref*{prop:split}} implies that
\[
    c_0\bigl((\ell_\infty(\Gamma_n))_{n\in\omega}\bigr)
    \equiv
    c_0\bigl((\ell_\infty(\Gamma_n))_{n\in S}\bigr)
    \oplus_\infty
    c_0\bigl((\ell_\infty(\Gamma_n))_{n\in F}\bigr).
\]
We then consider three cases.

\medskip
\noindent\textbf{Case 1: $S=\varnothing$.}
Then all $\Gamma_n$ are finite and nonempty. For each $n\in\omega$,
let $d_n=|\Gamma_n|\geq 1$.
Then \hyperref[prop:bounded-reindex]{Proposition~\ref*{prop:bounded-reindex}}
implies that $\ell_\infty(\Gamma_n)\equiv\ell_\infty^{d_n}$.
Then \hyperref[prop:coordinate-iso]{Remark~\ref*{prop:coordinate-iso}} gives
\[
    c_0\bigl((\ell_\infty(\Gamma_n))_{n\in\omega}\bigr)
    \equiv c_0\bigl((\ell_\infty^{d_n})_{n\in\omega}\bigr).
\]
Thus it suffices to show that
$c_0((\ell_\infty^{d_n})_{n\in\omega})\equiv c_0$.

Define
\[
    D=\{(n,j)\in\omega^2:0\leq j<d_n\}.
\]
Note that $|\omega\times\{0\}|=\aleph_0$ and
$\omega\times\{0\}\subseteq D$ since all $d_n\geq 1$.
Hence $|D|\geq\aleph_0$. But $D\subseteq\omega^2$, so
$|D|\leq|\omega^2|=\aleph_0$. Thus $D$ is countably infinite.
There is therefore a bijection $h:\omega\to D$.
For each $k\in\omega$, write $h(k)=(n_k,j_k)$. Define
\[
    \Phi_1:c_0\bigl((\ell_\infty^{d_n})_{n\in\omega}\bigr)
    \to c_0
\]
by $\Phi_1((\bar{x}_n)_{n\in\omega})=(y_k)_{k\in\omega}$,
where $y_k=\bar{x}_{n_k}(j_k)$.
For every $\varepsilon>0$, only finitely many $n\in\omega$ satisfy
$\|\bar{x}_n\|_\infty\geq\varepsilon$.
Since each $\bar{x}_n$ is a finite list, only finitely many
$k\in\omega$ satisfy $|y_k|\geq\varepsilon$.
Hence $y_k\to 0$ as $k\to\infty$, so $(y_k)_{k\in\omega}\in c_0$.
Thus $\Phi_1$ is well-defined.

Conversely, given $(y_k)_{k\in\omega}\in c_0$, define
\[
    \bar{x}_n(j)=y_{h^{-1}(n,j)},\qquad 0\leq j<d_n.
\]
For every $\varepsilon>0$, only finitely many $\bar{x}_n(j)$
have absolute value at least $\varepsilon$.
Hence only finitely many $n\in\omega$ satisfy
$\|\bar{x}_n\|_\infty\geq\varepsilon$, so
$(\bar{x}_n)_{n\in\omega}\in c_0((\ell_\infty^{d_n})_{n\in\omega})$.
Thus $\Phi_1$ is well-defined and surjective.
Linearity and preservation of the norm are easy to show.
Thus $\Phi_1$ is an isometric isomorphism, completing Case 1.

\medskip
\noindent\textbf{Case 2: $0<|S|<\aleph_0$.}
Suppose $S$ is finite. Write $S=\{n_1,\ldots,n_k\}$ for some positive integer $k$.
Then \hyperref[prop:finite-sum]{Proposition~\ref*{prop:finite-sum}} gives
\[
    c_0\bigl((\ell_\infty(\Gamma_n))_{n\in S}\bigr)
    \equiv \bigoplus_{j=1}^{k}{}_{\infty}\ell_\infty(\Gamma_{n_j}).
\]
Then \hyperref[prop:bounded-reindex]{Proposition~\ref*{prop:bounded-reindex}}
yields $\ell_\infty(\Gamma_{n_j})\equiv\ell_\infty$,
since each $\Gamma_{n_j}$ is countably infinite.
Thus, by \hyperref[prop:absorption]{Proposition~\ref*{prop:absorption}},
\[
    \begin{aligned}
    c_0\bigl((\ell_\infty(\Gamma_n))_{n\in S}\bigr)
    &\equiv \underbrace{\ell_\infty\oplus_\infty\cdots\oplus_\infty\ell_\infty}_{k\text{ times}}\\
    &\equiv\ell_\infty.
    \end{aligned}
\]
Now, since $F$ is infinite and every $\Gamma_n$ with $n\in F$ is finite,
the argument in Case 1 directly gives
$c_0((\ell_\infty(\Gamma_n))_{n\in F})\equiv c_0$.
Hence
\[
    \begin{aligned}
    c_0\bigl((\ell_\infty(\Gamma_n))_{n\in\omega}\bigr)
    &\equiv c_0\bigl((\ell_\infty(\Gamma_n))_{n\in F}\bigr)
    \oplus_\infty c_0\bigl((\ell_\infty(\Gamma_n))_{n\in S}\bigr)\\
    &\equiv c_0\oplus_\infty\ell_\infty.
    \end{aligned}
\]

\medskip
\noindent\textbf{Case 3: $|S|=\aleph_0$.}
Then, for all $n\in S$,
\hyperref[prop:bounded-reindex]{Proposition~\ref*{prop:bounded-reindex}}
gives $\ell_\infty(\Gamma_n)\equiv\ell_\infty$.
Then \hyperref[prop:coordinate-iso]{Remark~\ref*{prop:coordinate-iso}} gives
\[
    c_0\bigl((\ell_\infty(\Gamma_n))_{n\in S}\bigr)
    \equiv c_0\bigl((\ell_\infty)_{n\in S}\bigr).
\]
Since $S$ is countably infinite, there exists a bijection $h:S\to\omega$.
Define
\[
    \Phi_2:c_0\bigl((\ell_\infty)_{n\in S}\bigr)
    \to c_0(\ell_\infty)
\]
by
\[
    \Phi_2((\bar{x}_n)_{n\in S})
    =(\bar{x}_{h^{-1}(k)})_{k\in\omega}.
\]
By \hyperref[prop:null-reindex]{Proposition~\ref*{prop:null-reindex}},
this reindexing map is an isometric isomorphism. Thus
\[
    c_0\bigl((\ell_\infty(\Gamma_n))_{n\in S}\bigr)
    \equiv c_0(\ell_\infty).
\]
Considering the cardinality of $F$, we again distinguish two cases.

\medskip
\noindent\textbf{Case 3.1: $|F|=\aleph_0$.}
Then, by the argument in Case 1,
$c_0((\ell_\infty(\Gamma_n))_{n\in F})\equiv c_0$.
Then, by \hyperref[prop:absorption]{Proposition~\ref*{prop:absorption}},
\[
    \begin{aligned}
    c_0\bigl((\ell_\infty(\Gamma_n))_{n\in\omega}\bigr)
    &\equiv c_0(\ell_\infty)\oplus_\infty c_0\\
    &\equiv c_0(\ell_\infty).
    \end{aligned}
\]

\medskip
\noindent\textbf{Case 3.2: $0<|F|<\aleph_0$.}
Let $F=\{n_1,\ldots,n_k\}$ be nonempty.
Let $d=\sum_{n\in F}|\Gamma_n|$.
\hyperref[prop:finite-sum]{Proposition~\ref*{prop:finite-sum}} yields
\[
    c_0\bigl((\ell_\infty(\Gamma_n))_{n\in F}\bigr)
    \equiv\bigoplus_{j=1}^{k}{}_{\infty}\ell_\infty(\Gamma_{n_j}).
\]
Since each $\Gamma_{n_j}$ is finite,
\hyperref[prop:bounded-reindex]{Proposition~\ref*{prop:bounded-reindex}} gives
\[
    \ell_\infty(\Gamma_{n_j})\equiv\ell_\infty^{d_{n_j}}.
\]
Consequently,
\[
    c_0\bigl((\ell_\infty(\Gamma_n))_{n\in F}\bigr)
    \equiv\bigoplus_{j=1}^{k}{}_{\infty}\ell_\infty^{d_{n_j}}.
\]
Then \hyperref[prop:finite-concatenation]{Proposition~\ref*{prop:finite-concatenation}} gives
\[
    \bigoplus_{j=1}^{k}{}_{\infty}\ell_\infty^{d_{n_j}}
    \equiv\ell_\infty^d.
\]
Finally, \hyperref[prop:absorption]{Proposition~\ref*{prop:absorption}} gives
\[
    \begin{aligned}
    c_0\bigl((\ell_\infty(\Gamma_n))_{n\in\omega}\bigr)
    &\equiv c_0(\ell_\infty)\oplus_\infty\ell_\infty^d\\
    &\equiv c_0(\ell_\infty).
    \end{aligned}
\]
\end{proof}

With this result, we are able to investigate the isometric classification of $c_{0,\mathcal F}$ and $c_{0,\mathcal B}$. We will end this section with the following remark:
\begin{remark}
The spaces $c_0$, $c_0\oplus_\infty\ell_\infty$, and
$c_0(\ell_\infty)$ are pairwise non-isomorphic.
The space $c_0$ is not isomorphic to the latter two
since $c_0$ is separable, whereas
$c_0\oplus_\infty\ell_\infty$ and $c_0(\ell_\infty)$ are not.
Moreover, it is a classical result that
$c_0\oplus_\infty\ell_\infty$ and $c_0(\ell_\infty)$
are not isomorphic to each other.
The ingredients of the proof can be found in the papers
of Phillips~\cite{Phillips1940} and Sobczyk~\cite{Sobczyk1941}.
\end{remark}

\section{The Spaces $c_{0,[\omega]^r}$ for Fixed Finite $r$}\label{sec:fixed}
In this section, we investigate the null sequence spaces 
associated with $[\omega]^r$ for positive integers $r$. 
We include this special case of our general classification of 
$c_{0,\mathcal F}$ and $c_{0,\mathcal B}$ because there exist 
isometric isomorphisms that can be explicitly constructed.

We first construct the isometric isomorphism between 
$c_{0,[\omega]^2}$ and $c_0(\ell_\infty)$. Then, using 
a similar construction, we establish the isometric 
isomorphism between $c_{0,[\omega]^r}$ and 
$c_0(\ell_\infty)$ for all $r\geq 2$.
\subsection{Definitions and Completeness}\label{subsec:fixeddef}
For $r\ge1$, $[\omega]^r=\{s\subseteq\omega:|s|=r\}$.
Following Kubi\'s and Szeptycki~\cite{KubisSzeptycki},
a function $f:[\omega]^r\to\K$ converges to some $L$ in $\K$ along
$[\omega]^r$ if for every $\varepsilon>0$ some finite
$F\subseteq\omega$ satisfies $|f(s)-L|<\varepsilon$ for all
$s\in[\omega\setminus F]^r$.
Equivalently, for some $N\in\omega$, $\min s\ge N$
implies $|f(s)-L|<\varepsilon$. 
\begin{definition}\label{def:fixedspace}
For $r\ge1$, define
\[\ell_{\infty,[\omega]^r}=\{f:[\omega]^r\to\K:\sup_{s\in[\omega]^r}|f(s)|<\infty\},\qquad \|f\|_\infty=\sup_{s\in[\omega]^r}|f(s)|,\]
\[c_{0,[\omega]^r}
=\{f\in\ell_{\infty,[\omega]^r}:
f\text{ converges to zero along }[\omega]^r\}.\]
\end{definition}
We have $\ell_{\infty,[\omega]^r}=\ell_\infty([\omega]^r)$, but $c_{0,[\omega]^r}$ differs from ordinary $c_0([\omega]^r)$ for $r\ge2$. For $r=1$, $c_{0,[\omega]^1}=c_0$. 

M\'oricz~\cite{Moricz1991} showed that
${}_0c_2^{PB}\iso c_0(\ell_\infty)$. Although ${}_0c_2^{PB}$ and $c_{0,[\omega]^2}$ are defined differently, one can construct an isometric isomorphism between these two spaces. M\'oricz's work provides motivation for our approach.
\begin{proposition}\label{prop:fixed-banach}
For every $r\ge1$, $c_{0,[\omega]^r}$ is a closed linear subspace of $\ell_{\infty,[\omega]^r}$ and therefore a Banach space.
\end{proposition}
\begin{proof}
Linearity follows from the fact that the union of two 
finite sets is finite, together with the definition of 
convergence along $[\omega]^r$.

For closedness, suppose $f$ lies in the closure of 
$c_{0,[\omega]^r}$. Given $\varepsilon>0$, choose 
$g\in c_{0,[\omega]^r}$ with 
$\|f-g\|_\infty<\varepsilon/2$. There exists a finite 
set $F\subseteq\omega$ such that $|g(s)|<\varepsilon/2$ 
for all $s\in[\omega\setminus F]^r$. Hence
\[
    |f(s)|\leq |f(s)-g(s)|+|g(s)|<\varepsilon
\]
for all $s\in[\omega\setminus F]^r$. Thus 
$f\in c_{0,[\omega]^r}$. Completeness follows.
\end{proof}
\subsection{An Intuitive Example: $c_{0,[\omega]^2}$}\label{subsec:dimension-two}
The space $c_{0,[\omega]^2}$ gives the first example. We give a direct proof of the result $c_{0,[\omega]^2}\iso c_0(\ell_\infty)$.
\begin{theorem}[Isometric Classification of $c_{0,[\omega]^2}$]\label{thm:dimension-two}
There is an isometric isomorphism $c_{0,[\omega]^2}\iso c_0(\ell_\infty)$.
\end{theorem}
\begin{proof}
First, define a map
\[
h:\omega^2\to[\omega]^2
\quad\text{by}\quad (n,k)\mapsto\{n,n+k+1\}.
\]
Then $h$ is bijective with inverse $h^{-1}(\{a,b\})=(a,b-a-1)$ for $a<b$.
Note that $\min h(n,k)=n$.

For $f\in c_{0,[\omega]^2}$, define
$\Phi(f)=((f(h(n,k)))_{k\in\omega})_{n\in\omega}$.
Write $\Phi(f)=(\bar{x}_n)_{n\in\omega}$, where
$\bar{x}_n=(f(h(n,k)))_{k\in\omega}$ for each $n\in\omega$.
Since $f$ is bounded, each $\bar{x}_n\in\ell_\infty$.
Given $\varepsilon>0$, choose $N\in\omega$ such that
$|f(s)|<\varepsilon/2$ whenever $\min s\geq N$.
For all $n\geq N$ and $k\in\omega$, we have
$|\bar{x}_n(k)|<\varepsilon/2$.
Thus $\|\bar{x}_n\|_\infty\leq\varepsilon/2<\varepsilon$.
Hence $\Phi(f)\in c_0(\ell_\infty)$.

Clearly, $\Phi$ is linear. Since $h$ is bijective,
\[
\|\Phi(f)\|
=\sup_{n,k\in\omega}|f(h(n,k))|
=\sup_{s\in[\omega]^2}|f(s)|
=\|f\|_\infty.
\]

For surjectivity, let $(\bar{x}_n)_{n\in\omega}\in c_0(\ell_\infty)$
and define $f(s)=\bar{x}_n(k)$, where $(n,k)=h^{-1}(s)$.
Clearly, $f$ is bounded.
Given $\varepsilon>0$, choose $N\in\omega$ such that
$\|\bar{x}_n\|_\infty<\varepsilon$ for all $n\geq N$.
Since $n=\min s$, we have $|f(s)|<\varepsilon$ whenever $\min s\geq N$.
Hence $f\in c_{0,[\omega]^2}$ and, by construction,
$\Phi(f)=(\bar{x}_n)_{n\in\omega}$.
Therefore, $\Phi$ is a surjective linear isometry between $c_{0,[\omega]^2}$ and  $c_0(\ell_\infty)$.
\end{proof}
\subsection{The General Case: $c_{0,[\omega]^r}$ for 
$r\ge2$}\label{subsec:general-r}

Now, we start to investigate the isometric classification for $c_{0,[\omega]^r}$ where $r$ is an arbitrary integer that is greater than 2.
\begin{theorem}[Isometric Classification of $c_{0,[\omega]^r}$]\label{thm:general-r}
For every integer $r\ge2$, $c_{0,[\omega]^r}\iso c_0(\ell_\infty)$.
\end{theorem}
\begin{proof}
Fix $r\geq 2$. Since $[\omega]^{r-1}$ is countably infinite, there is a bijection $h:\omega\to[\omega]^{r-1}$. Write
\[
h(k)=\{a_1(k)<a_2(k)<\cdots<a_{r-1}(k)\}.
\]
For illustrative purposes, one explicit choice of $h$ is the inverse
of the well-known bijection
\[
g:[\omega]^{r-1}\to\omega,\qquad
g(\{a_1<\cdots<a_{r-1}\})
=\sum_{i=1}^{r-1}\binom{a_i}{i},
\]
presented by
Genitrini and P\'epin~\cite{GenitriniPepin2021},
where $\binom{a_i}{i}=0$ if $a_i<i$.
This explicit construction will not be used in the subsequent proof.

Define the bijection $H:\omega^2\to[\omega]^r$ by
\[
H(n,k)=\{n,n+a_1(k)+1,\ldots,n+a_{r-1}(k)+1\},
\]
with inverse
\[
H^{-1}(\{b_0<\cdots<b_{r-1}\})
=\bigl(b_0,h^{-1}(\{b_1-b_0-1,\ldots,b_{r-1}-b_0-1\})\bigr).
\]
Note that $\min H(n,k)=n$.

For $f\in c_{0,[\omega]^r}$, define $\Phi(f)=((f(H(n,k)))_{k\in\omega})_{n\in\omega}$.
Write $\Phi(f)=(\bar{x}_n)_{n\in\omega}$, where $\bar{x}_n=(f(H(n,k)))_{k\in\omega}$.
Since $f$ is bounded, each $\bar{x}_n\in\ell_\infty$.
Given $\varepsilon>0$, choose $N\in\omega$ such that $|f(s)|<\varepsilon/2$ for all $s\in[\omega]^r$ such that $\min s\geq N$.
For all $n\geq N$ and $k\in\omega$, we have $|\bar{x}_n(k)|<\varepsilon/2$.
Thus $\|\bar{x}_n\|_\infty\leq\varepsilon/2<\varepsilon$, and hence $\Phi(f)\in c_0(\ell_\infty)$.

Clearly, $\Phi$ is linear, and since $H$ is bijective,
\[
\|\Phi(f)\|=\sup_{n,k\in\omega}|f(H(n,k))|
=\sup_{s\in[\omega]^r}|f(s)|=\|f\|_\infty.
\]

For surjectivity, let $(\bar{y}_n)_{n\in\omega}\in c_0(\ell_\infty)$ and define $g(s)=\bar{y}_n(k)$, where $(n,k)=H^{-1}(s)$.
Then clearly, $g$ is bounded. Given $\varepsilon>0$, choose $N\in\omega$ such that $\|\bar{y}_n\|_\infty<\varepsilon$ for all $n\geq N$.
Since $n=\min s$, we have $|g(s)|<\varepsilon$ whenever $\min s\geq N$.
Hence $g\in c_{0,[\omega]^r}$ and, by construction, $\Phi(g)=(\bar{y}_n)_{n\in\omega}$.
Therefore, $\Phi$ is a surjective linear isometry between $c_{0,[\omega]^r}$ and $c_0(\ell_\infty)$.
\end{proof}
As a consequence, for all $r,q\ge 3$,
$c_{0,[\omega]^r}\iso c_{0,[\omega]^{q}}$.

\section{The Space $c_{0,\mathcal F}$ with Fibers}\label{sec:fibers}
In this section, we investigate the isometric structure of 
$c_{0,\mathcal F}$ for arbitrary fronts $\mathcal F$. 
The method we used in 
\hyperref[sec:fixed]{Section~\ref*{sec:fixed}} 
encounters certain difficulties here: the explicit isometric isomorphism we build in previous section can not directly apply to arbitrary fronts. Hence, it would be difficult to establish a general result using such an approach.

Thus, we will use a natural variation of the sections 
introduced in \hyperref[sec:fronts]{Section~\ref*{sec:fronts}}, 
which we call fibers. Using this tool together with 
\hyperref[thm:threecases]{Theorem~\ref*{thm:threecases}}, 
we establish the main result \eqref{eq:front-main} in the 
Introduction. Then, focusing on barriers as a special case 
of fronts, we establish result \eqref{eq:barrier-main}.
\subsection{Fibers of a Front}

We now recall the notion of a fiber of a front. 
In topology and related fields, given a map $f:X\to Y$, 
the fiber over $y\in Y$ refers to the set $f^{-1}(\{y\})$. 
In our context, we use the term fiber to denote 
the preimage of $\{n\}$ under the minimum map 
$\min:\mathcal F\to\omega$ of a given front.

\begin{definition}
\label{def:fiber}
Let $\mathcal F$ be a front on $\omega$. For each 
$n\in\omega$, its $n$-th fiber is
\[
    \Gamma_n=\{s\in\mathcal F:\min s=n\}.
\]
As every barrier is a front, the fibers of a 
barrier $\mathcal B$ are defined in the same way.
\end{definition}

Fibers are closely related to the sections introduced in \hyperref[sec:fronts]{Section~\ref*{sec:fronts}}. Indeed, a natural 
bijection between $\mathcal F_n$ and $\Gamma_n$, 
for each $n\in\omega$, is given by 
$t\mapsto\{n\}\cup t$. Thus $|\mathcal F_n|=|\Gamma_n|$. So fibers are all at most countable. Furthermore, using a proof similar to that of \hyperref[prop:sectionprop]{Proposition~\ref*{prop:sectionprop}}, one could get the following: 

\begin{proposition}
\label{prop:fiber-decomposition}
For a given front $\mathcal F$, the fibers $\Gamma_n$ 
are nonempty and pairwise disjoint. Moreover,
\[
    \mathcal F=\bigsqcup_{n\in\omega}\Gamma_n.
\]
\end{proposition}

One should note 
that a fiber of a front is neither a front nor a barrier 
on any $M\in[\omega]^\infty$. Indeed, for any $n\in\omega$, 
all members of $\Gamma_n$ contain $n$, so $\Gamma_n$ fails 
the P-block property for $M\setminus\{n\}\in[M]^\infty$.

We will include the following standard fact that will be needed for our main theorem.

\begin{proposition}
\label{prop:fiber-cardinality}
Let $\mathcal F$ be a front. For every $n\in\omega$, either
\[
    \Gamma_n=\{\{n\}\}
    \qquad\text{or}\qquad
    |\Gamma_n|=\aleph_0.
\]
\end{proposition}

\begin{proof}
Suppose $\Gamma_n$ is finite. We claim that 
$\{n\}\in\mathcal F$. Suppose, towards a contradiction, 
that $\{n\}\notin\mathcal F$. Then every $s\in\Gamma_n$ 
has at least two elements. Since $\Gamma_n$ is finite, 
the set
\[
    F=\bigcup_{s\in\Gamma_n}(s\setminus\{n\})
\]
is finite. Choose an infinite set 
$M\subseteq(\omega/n)\setminus F$ and put 
$N=\{n\}\cup M$. By the P-block property of 
$\mathcal F$, there exists $t\in\mathcal F$ such that 
$t\sqsubseteq N$. Since $\min t=n$, we have 
$t\in\Gamma_n$. Moreover, since $\{n\}\notin\mathcal F$, 
we have $t\setminus\{n\}\neq\varnothing$. However, 
by the definition of $F$ and the choice of $M$,
\[
    t\setminus\{n\}\subseteq F\cap M=\varnothing,
\]
a contradiction. Thus $\{n\}\in\mathcal F$. Since 
$\{n\}\sqsubseteq s$ for all $s\in\Gamma_n$, we have 
$\Gamma_n=\{\{n\}\}$ by the antichain property.

Finally, by \hyperref[prop:fiber-decomposition]{Proposition~\ref*{prop:fiber-decomposition}}, 
each fiber is at most countable, so every infinite fiber 
is countably infinite.
\end{proof}

As a consequence, a front is either $[\omega]^1$ or has at least one countably infinite fiber. 

\begin{proposition}
\label{prop:barrier-fibers}
Let $\mathcal B$ be a barrier on $\omega$. If $\Gamma_n$ 
is infinite for some $n\in\omega$, then $\Gamma_m$ 
is infinite for every $m>n$.
\end{proposition}

\begin{proof}
Suppose, towards a contradiction, that $\Gamma_n$ 
is infinite and $\Gamma_m$ is finite for some $m>n$. 
By \hyperref[prop:fiber-cardinality]{Proposition~\ref*{prop:fiber-cardinality}}, we have
$\Gamma_m=\{\{m\}\}$, whereas $\{n\}\notin\mathcal B$. 
Apply the P-block property of $\mathcal B$ to the 
infinite set
\[
    N=\{n,m\}\cup(\omega/m).
\]
There exists $s\in\mathcal B$ such that $s\sqsubseteq N$. 
Since $\min s=n$ and $\{n\}\notin\mathcal B$, we have 
$|s|\geq 2$. Hence $m\in s$, and therefore
\[
    \{m\}\subsetneq s.
\]
Since both $\{m\}$ and $s$ belong to $\mathcal B$, 
this contradicts the Sperner property of $\mathcal B$. 
Thus $\Gamma_m$ is infinite for every $m>n$.
\end{proof}

As a consequence, either $\mathcal B=[\omega]^1$ 
or there exists $N\in\omega$ such that 
$|\Gamma_n|=\aleph_0$ for every $n\geq N$.

\subsection{The Fiber Representation of $c_{0,\mathcal F}$ 
and $c_{0,\mathcal B}$}
\label{sec:fiber-representation}

Now we introduce the space $c_{0,\mathcal F}$. Inspired 
by the notion of convergence along barriers introduced by 
Corral, Memarpanahi, and Szeptycki~\cite{CorralMemarpanahiSzeptycki}, 
whose definition of a barrier corresponds to our definition 
of a front, we define convergence along fronts as follows. 
For a front $\mathcal F$ on $\omega$, a function 
$f:\mathcal F\to\mathbb K$ converges to $L\in\mathbb K$ 
along $\mathcal F$ if for every $\varepsilon>0$, there 
exists a finite set $F\subseteq\omega$ such that 
$|f(s)-L|<\varepsilon$ for all 
$s\in\mathcal F\upharpoonright(\omega\setminus F)$. 
Equivalently, for every $\varepsilon>0$, there exists 
$N\in\omega$ such that $\min s\geq N$ implies 
$|f(s)-L|<\varepsilon$ for all $s\in\mathcal F$.

Since barriers are a special case of fronts, the convergence 
condition for a function $f:\mathcal B\to\mathbb K$ 
is exactly the same.

\begin{definition}
\label{def:c0-front}
For a front $\mathcal F$ on $\omega$, define
\[
    \ell_{\infty,\mathcal F}
    =
    \left\{
        f:\mathcal F\to\mathbb K:
        \sup_{s\in\mathcal F}|f(s)|<\infty
    \right\},
    \qquad
    \|f\|_\infty=\sup_{s\in\mathcal F}|f(s)|,
\]
and
\[
    c_{0,\mathcal F}
    =
    \left\{
        f\in\ell_{\infty,\mathcal F}:
        f\text{ converges to zero along }\mathcal F
    \right\}.
\]
\end{definition}

In particular, for a barrier $\mathcal B$, the definitions 
of $\ell_{\infty,\mathcal B}$ and $c_{0,\mathcal B}$ are 
obtained by replacing $\mathcal F$ with $\mathcal B$.

The space $c_{0,[\omega]^r}$ in \hyperref[sec:fixed]{Section~\ref*{sec:fixed}} 
is a special case of both $c_{0,\mathcal F}$ and 
$c_{0,\mathcal B}$.

\begin{proposition}
\label{prop:fiber-representation}
Let $\mathcal F$ be a front on $\omega$ and let $\Gamma_n$ 
denote its $n$-th fiber. Then
\[
    c_{0,\mathcal F}
    \equiv
    c_0\bigl((\ell_\infty(\Gamma_n))_{n\in\omega}\bigr).
\]
\end{proposition}

\begin{proof}
By \hyperref[prop:fiber-decomposition]{Proposition~\ref*{prop:fiber-decomposition}},
\[
    \mathcal F=\bigsqcup_{n\in\omega}\Gamma_n.
\]
Define
\[
    \Phi:c_{0,\mathcal F}\to
    c_0\bigl((\ell_\infty(\Gamma_n))_{n\in\omega}\bigr),
    \qquad
    \Phi(f)=(f\upharpoonright\Gamma_n)_{n\in\omega}.
\]

For each $f\in c_{0,\mathcal F}$, its restriction
$x_n=f\upharpoonright\Gamma_n$ is bounded. Given 
$\varepsilon>0$, choose a finite set $F\subseteq\omega$ 
such that $|f(s)|<\varepsilon/2$ for 
$s\in\mathcal F\upharpoonright(\omega\setminus F)$, 
and choose $N\in\omega$ such that 
$F\subseteq\{0,\ldots,N-1\}$. If $n\geq N$ and 
$s\in\Gamma_n$, then $s\cap F=\varnothing$, so
\[
    \|x_n\|_{\ell_\infty(\Gamma_n)}\leq\frac{\varepsilon}{2}
    <\varepsilon.
\]
Hence $\Phi$ is well-defined. It is linear, and the 
disjoint decomposition yields
\[
    \|\Phi(f)\|
    =
    \sup_{n\in\omega}\sup_{s\in\Gamma_n}|f(s)|
    =
    \sup_{s\in\mathcal F}|f(s)|
    =
    \|f\|_\infty.
\]

Conversely, let
$(y_n)_{n\in\omega}\in
c_0\bigl((\ell_\infty(\Gamma_n))_{n\in\omega}\bigr)$
and define $f(s)=y_{\min s}(s)$ for $s\in\mathcal F$. 
This is well-defined and bounded. For $\varepsilon>0$, 
choose $N\in\omega$ such that $\|y_n\|_{\ell_\infty(\Gamma_n)}<\varepsilon$ 
for all $n\geq N$, and put $F=\{0,\ldots,N-1\}$. 
For $s\in\mathcal F\upharpoonright(\omega\setminus F)$, 
we have $\min s\geq N$ and
\[
    |f(s)|\leq\|y_{\min s}\|_{\ell_\infty(\Gamma_{\min s})}<\varepsilon.
\]
Thus $f\in c_{0,\mathcal F}$ and 
$\Phi(f)=(y_n)_{n\in\omega}$. This shows surjectivity.
\end{proof}

Hence, by \hyperref[Remark:Banach2]{Remark~\ref*{Remark:Banach2}} and 
\hyperref[prop:bounded-banach]{Proposition~\ref*{prop:bounded-banach}}, 
$c_{0,\mathcal F}$ is a Banach space.

\subsection{Isometric Classification of $c_{0,\mathcal F}$ and $c_{0,\mathcal B}$}
\label{sec:classification}

By \hyperref[prop:fiber-representation]{Proposition~\ref*{prop:fiber-representation}}, we can apply the results in \hyperref[sec:spaces]{Section~\ref*{sec:spaces}} to obtain our main results.

\begin{theorem}[Isometric Classification of $c_{0,\mathcal F}$]
\label{thm:front-classification}
Let $\mathcal F$ be a front on $\omega$ and let $\Gamma_n$ denote its $n$-th fiber. Then:
\begin{enumerate}
    \item $c_{0,\mathcal F}\equiv c_0$ if and only if $\mathcal F=[\omega]^1$.
    \item $c_{0,\mathcal F}\equiv c_0\oplus_\infty\ell_\infty$ if and only if $\mathcal F\neq[\omega]^1$ but there exists $N\in\omega$ such that
    \[
        \mathcal F\upharpoonright(\omega/N)=[\omega/N]^1.
    \]
    \item $c_{0,\mathcal F}\equiv c_0(\ell_\infty)$ if and only if, for every $N\in\omega$,
    \[
        \mathcal F\upharpoonright(\omega/N)\neq[\omega/N]^1.
    \]
\end{enumerate}
\end{theorem}

\begin{proof}
By \hyperref[prop:fiber-representation]{Proposition~\ref*{prop:fiber-representation}},
\[
    c_{0,\mathcal F}\equiv c_0\bigl((\ell_\infty(\Gamma_n))_{n\in\omega}\bigr).
\]
Let $S=\{n\in\omega:|\Gamma_n|=\aleph_0\}$. By \hyperref[prop:fiber-decomposition]{Propositions~\ref*{prop:fiber-decomposition}} and~\hyperref[prop:fiber-cardinality]{\ref*{prop:fiber-cardinality}}, $S=\varnothing$ if and only if $\mathcal F=[\omega]^1$.

Moreover, for every $N\in\omega$,
\[
\begin{aligned}
    \mathcal F\upharpoonright(\omega/N)
    &=\{s\in\mathcal F:s\subseteq\omega/N\}\\
    &=\{s\in\mathcal F:\min s>N\}\\
    &=\bigsqcup_{n>N}\{s\in\mathcal F:\min s=n\}\\
    &=\bigsqcup_{n>N}\Gamma_n.
\end{aligned}
\]
Consequently, $S\subseteq\{0,\ldots,N\}$ if and only if $\Gamma_n=\{\{n\}\}$ for all $n>N$, if and only if $\mathcal F\upharpoonright(\omega/N)=[\omega/N]^1$.

Thus, the conditions in (1), (2), and (3) correspond precisely to $S=\varnothing$, $0<|S|<\aleph_0$, and $|S|=\aleph_0$, respectively. The conclusion then follows from \hyperref[thm:threecases]{Theorem~\ref*{thm:threecases}} and the pairwise distinctness of the three isometric types.
\end{proof}

\begin{remark}
\label{rem:three-types}
In the first case, under the natural identification of 
$\{n\}$ with $n$, we have equality rather than merely an 
isometric isomorphism. All three cases can occur: the 
first and third cases are witnessed by $[\omega]^1$ and 
$[\omega]^2$, respectively, and the second case is 
witnessed by the front in 
\hyperref[ex:front-not-barrier]{Example~\ref*{ex:front-not-barrier}}.
\end{remark}

However, as we know, \hyperref[ex:front-not-barrier]{Example~\ref*{ex:front-not-barrier}} is only a front but not a barrier. In general, the second case is impossible for barriers by \hyperref[prop:barrier-fibers]{Proposition~\ref*{prop:barrier-fibers}}.

\begin{theorem}[Isometric Classification of $c_{0,\mathcal B}$]
\label{thm:barrier-classification}
Let $\mathcal B$ be a barrier on $\omega$. Then
\[
    c_{0,\mathcal B}\equiv
    \begin{cases}
        c_0, & \mathcal B=[\omega]^1,\\
        c_0(\ell_\infty), & \mathcal B\neq[\omega]^1.
    \end{cases}
\]
\end{theorem}

\begin{proof}
The first case is already known. For the second case, \hyperref[prop:fiber-cardinality]{Propositions~\ref*{prop:fiber-cardinality}} and~\hyperref[prop:barrier-fibers]{\ref*{prop:barrier-fibers}} give an $N\in\omega$ such that $|\Gamma_n|=\aleph_0$ for all $n\geq N$. Hence
\[
    |\{n\in\omega:|\Gamma_n|=\aleph_0\}|=\aleph_0.
\]
The conclusion follows from the third case of \hyperref[thm:front-classification]{Theorem~\ref*{thm:front-classification}}, together with \hyperref[prop:fiber-representation]{Proposition~\ref*{prop:fiber-representation}}.
\end{proof}

\section*{Acknowledgments}

This work originated as part of an undergraduate research project in the summer of 2026 under the 
supervision of Professor Motakis and Professor Szeptycki in York University. The authors would 
like to thank their supervisors for their excellent guidance and support. 
The first author was supported by NSERC Grants RGPIN-2021-03639 
and NSERC Grants RGPIN-2025-06324, and the second author was supported by an 
NSERC Undergraduate Student Research Award (USRA).\\

\noindent\textbf{Declaration of AI Use.}
ChatGPT (OpenAI) was used solely for grammatical corrections in the 
manuscript and for searching for references. All mathematical results, 
arguments, and proofs were developed independently by the authors 
and their supervisors.

\end{document}